\documentclass[11pt,reqno]{amsart}
\usepackage{amsmath,amssymb,url}
\usepackage{enumitem}
\usepackage[letterpaper,hmargin=1.25in,vmargin=1in,includehead]{geometry}
\usepackage{hyperref}

\hypersetup{
  hidelinks,
  pdftitle={The splitting variety of the bichain 3\_n},
  pdfauthor={Mengyu Luo and Jie Zhang}
}

\numberwithin{equation}{section}

\theoremstyle{plain}
\newtheorem{theorem}{Theorem}[section]
\newtheorem{lemma}[theorem]{Lemma}
\newtheorem{proposition}[theorem]{Proposition}
\newtheorem{corollary}[theorem]{Corollary}

\theoremstyle{definition}
\newtheorem{definition}[theorem]{Definition}
\newtheorem{example}[theorem]{Example}
\newtheorem{remark}[theorem]{Remark}

\DeclareMathOperator{\id}{id}
\DeclareMathOperator{\Map}{Map}
\newcommand{\V}{\mathcal{V}}
\newcommand{\BCh}{\text{\normalfont\sffamily BCh}}

\title[The splitting variety of $3_n$]
      {The splitting variety of the bichain $3_n$}

\author[M. Luo]{Mengyu Luo}
\address[Mengyu Luo]{School of Mathematics, Sichuan University,
Chengdu 610064, China}
\email{lmysrem@qq.com}

\author[J. Zhang]{Jie Zhang}
\address[Jie Zhang]{School of Mathematics, Sichuan University,
Chengdu 610064, China}
\email{zjandzxz@qq.com}

\thanks{Mengyu Luo is the corresponding author.}

\begin{document}

\begin{abstract}
Let $\BCh$ be the variety generated by all bichains and let $3_n$
be the three-element bichain with multiplicative order $1<2<3$
and additive order $3<1<2$. We prove that the largest subvariety
of $\BCh$ omitting $3_n$ is generated by the four-element bichain
$\mathrm B$ with multiplicative order $1<2<3<4$ and additive order
$1<3<2<4$. This settles a conjecture of Harding, Walker and Walker.
The truth-value algebra of type-2 fuzzy sets, equipped with only
its two convolution operations, also generates this splitting
variety. Among the subvarieties of $\BCh$, the splitting variety
is uniquely determined by the bichains it contains. A six-element
counterexample shows that this property fails in general, giving
a negative answer to a question of Harding and Romanowska.
\end{abstract}

\maketitle


\section{Introduction}

A \emph{bichain} is an algebra with two binary operations,
multiplication and addition, given respectively by the minimum
in one total order and the maximum in a second total order.
Following \cite{Harding2016}, we write $\V(X)$ for the variety generated by
an algebra $X$ and $\BCh$ for the variety generated by all bichains.

In their study of type-2 fuzzy sets, Harding, Walker and Walker
\cite[Theorem~7.8.3]{Harding2016} showed that the two convolution operations
induced by minimum and maximum on the truth-value algebra satisfy
exactly the same identities as the operations of a four-element
bichain $\mathrm B$. They asked whether $\V(\mathrm B)$ is the
largest subvariety of $\BCh$ omitting a particular three-element
bichain $3_n$ \cite[Question~8.2]{Harding2012}. In the original
formulation of the question, $3_n$ is denoted by $S$. The orders
on $\mathrm B$ and $3_n$ are given in Section~\ref{sec:prelim}.

The largest subvariety of $\BCh$ omitting $3_n$ is called the
\emph{splitting variety of $3_n$ in $\BCh$}. We denote it by $W$.
By \cite[Proposition~7.1]{Harding2012}, $W$ is defined within $\BCh$
by the doubled meet-distributive law
\begin{equation}\label{intro:relative}
        x(y+z)(xy+xz)\ \approx\ x(y+z)+(xy+xz).
\end{equation}
Equivalently, $W$ consists of the algebras in $\BCh$ that have no
subalgebra isomorphic to $3_n$
\cite[Definition~8.1.10 and Theorems~8.1.11 and~8.4.4]{Harding2016}.

Harding, Walker and Walker \cite[Theorem~8.5.2]{Harding2016} showed that
$W$ and $\V(\mathrm B)$ contain exactly the same bichains. In particular,
$\mathrm B\in W$, so $\V(\mathrm B)\subseteq W$.
The difficulty in proving the reverse inclusion lies in passing
from bichains to arbitrary members of $W$. Every member of $\BCh$
is a homomorphic image of a subdirect product of bichains. Even
when the image belongs to $W$, the factors in a given representation
need not belong to $W$. For example, identifying $1$ and $2$ in
$3_n$ gives a quotient isomorphic to the subalgebra $\{2,3\}$ of
$\mathrm B$. Thus the quotient belongs to $W$, although $3_n$ does not.

Our main result (Theorem~\ref{thm:main}) establishes the equality
$W=\V(\mathrm B)$, settling the conjecture of Harding, Walker and
Walker. The proof in Sections~\ref{sec:tools} and~\ref{sec:main}
proceeds by contradiction. If an identity $s\approx t$ of
$\mathrm B$ fails in $W$, we start with a finite counterexample
of least size. The key is to separate $s$ and $t$ in a bichain
while preserving, for every term, the property that its value is
a right identity for $\tau(x,y)=x+xy$. We then construct an
assignment in $\mathrm B$ and derive a contradiction by examining
the subterms of $s$.

For the truth-value algebra of type-2 fuzzy sets, our theorem
gives a relative equational basis. Within $\BCh$, the single
identity \eqref{intro:relative} implies all identities of the two
convolution operations (Corollary~\ref{cor:truth}).

Our theorem also shows that $\V(\mathrm B)$ is uniquely determined
among the subvarieties of $\BCh$ by the bichains it contains.
Indeed, any subvariety $\mathcal U$ with the same bichains contains
$\mathrm B$ and omits $3_n$, so
\[
        \V(\mathrm B)\subseteq\mathcal U\subseteq W=\V(\mathrm B).
\]
Harding and Romanowska \cite[Problem~6]{Harding2017b} asked whether every
subvariety of $\BCh$ is generated by the bichains it contains.
An affirmative answer would force any two subvarieties with the
same bichains to coincide and would in particular give
$W=\V(\mathrm B)$, as observed in \cite[p.~156]{Harding2016}.
In Theorem~\ref{thm:six} we construct two distinct subvarieties
that properly contain $\V(\mathrm B)$ and have exactly the same
bichains. A six-element algebra belongs to one but not the other,
giving a negative answer to the question of Harding and Romanowska.

\section{Preliminaries}\label{sec:prelim}

We consider nonempty algebras with two binary operations $\cdot$
and $+$. We write $xy$ for $x\cdot y$ and give multiplication
precedence over addition. For a fixed assignment in an algebra $A$,
we denote the value of a term $w$ by $w_A$.

In each member of $\BCh$ both operations are associative, commutative
and idempotent. They induce the meet and join orders, respectively,
given by
\[
   u\le_{\cdot}v \iff uv=u,\qquad
   u\le_{+}v \iff u+v=v.
\]
These orders are total in a bichain but need not be total in an
arbitrary member of $\BCh$. A weak inequality in either order can
be written as an identity. Thus any such inequality valid in all
bichains holds throughout $\BCh$.

Following \cite[Figures~8.1 and~8.2]{Harding2016}, we label the elements
of $\mathrm B$ and $3_n$ so that their orders are
\[
\begin{array}{c@{\qquad}c@{\qquad}c}
 & \text{multiplicative order} & \text{additive order}\\[2pt]
 \mathrm B & 1<2<3<4 & 1<3<2<4\\
 3_n & 1<2<3   & 3<1<2
\end{array}
\]
Each operation on a bichain returns one of its two arguments, so
every nonempty subset is a subalgebra.

By \cite[Proposition~8.3.5]{Harding2016}, the variety $\BCh$ is
\emph{locally finite}, meaning that every finitely generated
algebra in $\BCh$ is finite.

The pair $(W,\V(3_n))$ is a \emph{splitting pair}
\cite{Harding2016,Jipsen1992}, meaning that every subvariety $\mathcal U$
of $\BCh$ satisfies exactly one of the inclusions
$\mathcal U\subseteq W$ and $\V(3_n)\subseteq\mathcal U$.

The \emph{double} of an identity $P\approx Q$ is the identity
$PQ\approx P+Q$ \cite{Harding2016}. In particular, \eqref{intro:relative}
is the double of meet distributivity \cite{Harding2017a}.
We shall use the following form of this identity.

\begin{lemma}\label{lem:order}
Let $A\in\BCh$ and put $P=p(x+y)$ and $Q=px+py$ for $p,x,y\in A$.
Then $PQ=P+Q$ if and only if
\begin{equation}\label{sp:orderlaw}
                         px+py\le_{\cdot}x+y .
\end{equation}
\end{lemma}
\begin{proof}
In a bichain $Q$ is either $px$ or $py$, so $pQ=Q$. Also, $x+y$
is either $x$ or $y$, whence $P\in\{px,py\}$ and $P+Q=Q$.
Both identities therefore hold throughout $\BCh$. It follows that
$PQ=(x+y)pQ=(x+y)Q$. Consequently,
\[
  PQ=P+Q \iff (x+y)Q=Q \iff Q\le_{\cdot}x+y.
\]
\end{proof}

In $3_n$, taking $(p,x,y)=(2,1,3)$ gives $P=1$ and $Q=2$.
Thus $PQ=1\ne 2=P+Q$, so \eqref{intro:relative} fails.

We recall the argument of \cite[proof of Proposition~7.3]{Harding2012}
showing that $\mathrm B$ satisfies \eqref{intro:relative}.
Let $D=\{1,2,4\}$ and define $h\colon \mathrm B\to D$ by sending $3$
to $2$ and fixing every other element. Since $2$ and $3$ are
adjacent in both orders, $h$ preserves both orders and hence
both operations.

The two orders on $D$ coincide, so $D$ is a distributive lattice.
Thus $h(P)=h(Q)$ for all $p,x,y\in\mathrm B$. If $P\ne Q$, then
$\{P,Q\}=\{2,3\}$, so $PQ=2=P+Q$. In either case $PQ=P+Q$,
proving $\V(\mathrm B)\subseteq W$.

Observe that the homomorphism $h$ is given by
\[
                       h(u)=u+u\cdot 2.
\]
This suggests replacing $2$ by an arbitrary element $a$ and
studying the resulting maps.
We write $\tau(x,y)=x+xy$ for the term denoted by $t(x,y)$ in
the discussion of Birkhoff systems in \cite{Bergman2020}.

\begin{definition}\label{def:right-identities}
Let $A\in\BCh$. For $a\in A$ define $R_a\colon A\to A$ by
$R_a(u)=\tau(u,a)=u+ua$.
We denote the set of \emph{right identities} for $\tau$ on $A$ by
\[
   I(A)=\{\,a\in A\mid \tau(u,a)=u\text{ for every }u\in A\,\}.
\]
\end{definition}

Thus $a\in I(A)$ exactly when $R_a=\id_A$. If $A$
is a lattice, then $I(A)=A$ by the absorption law $u+ua=u$.

Every member of $\BCh$ satisfies Birkhoff's equation \cite{Harding2016}.
In our notation,
\[
                  R_a(u)=u+ua=u(u+a).
\]
Indeed, in a bichain both expressions equal $u$ if $u\le_{\cdot}a$
and $u+a$ otherwise.

In a bichain we say that $a$ \emph{strictly dominates} $u$ if
$a<_{\cdot}u$ and $u<_{+}a$.

\begin{proposition}\label{prop:right-bichain}
Let $A$ be a bichain and $a\in A$.
\begin{enumerate}[label=\textup{(\roman*)},leftmargin=1.2\parindent]
\item The map $R_a$ sends each point strictly dominated
by $a$ to $a$ and fixes all other points. Thus $a\in I(A)$ if and
only if $a$ strictly dominates no point.
\item If $a\in I(A)$, then for every $u\in A$,
\[
\begin{aligned}
 a\le_{\cdot}u &\quad\Longrightarrow\quad a\le_+u,\\
 u\le_+a       &\quad\Longrightarrow\quad u\le_{\cdot}a.
\end{aligned}
\]
\end{enumerate}
\end{proposition}
\begin{proof}
\textup{(i)} If $u\le_{\cdot}a$, then $R_a(u)=u+u=u$. Otherwise
$ua=a$, so $R_a(u)=u+a$ differs from $u$ precisely when $u<_+a$,
in which case it equals $a$. Thus $R_a$ is the identity exactly
when $a$ strictly dominates no point.

\textup{(ii)} Suppose $a\in I(A)$. Since both orders are total,
failure of either implication would give $a<_{\cdot}u$ and $u<_+a$.
Then $a$ would strictly dominate $u$, contrary to \textup{(i)}.
\end{proof}

In $\mathrm B$ only $2$ strictly dominates a point, namely $3$. Thus
$I(\mathrm B)=\{1,3,4\}$, whereas the common fixed points of all
$R_a$ are $1,2,4$.

Right identities are preserved by surjective homomorphisms.
Indeed, if $\varphi\colon A\to A'$ is a surjective homomorphism and
$a\in I(A)$, then for every $u\in A$,
\[
          R_{\varphi(a)}(\varphi(u))=\varphi(R_a(u))=\varphi(u).
\]
Hence $\varphi(a)\in I(A')$.

A preimage of a right identity need not be a right identity.
For example, consider the homomorphism $h\colon \mathrm B\to D$ defined
after Lemma~\ref{lem:order}. Since $D$ is a lattice,
$h(2)=h(3)=2\in I(D)$, yet $2\notin I(\mathrm B)$ because
$R_2(3)=2\ne3$ in $\mathrm B$.

\section{Retractions and separation of term values}\label{sec:tools}

Suppose an identity $s\approx t$ of $\mathrm B$ fails in $W$.
We shall use the maps $R_a$ to study a finite counterexample of
least size and to find a bichain in which $s$ and $t$ still take
different values. We then describe how to pass from an assignment
in this bichain to one in $\mathrm B$.

Recall that an idempotent endomorphism is a retraction onto its
image.

\begin{lemma}\label{sp:param}
Let $A\in\BCh$ and $a\in A$.
\begin{enumerate}[label=\textup{(\roman*)},leftmargin=1.2\parindent]
\item For every $u\in A$ and $\star\in\{\cdot,+\}$,
\begin{equation}\label{sp:absorb}
 R_a^2=R_a,\qquad a\star R_a(u)=a\star u .
\end{equation}
The image $R_a(A)$ is a subalgebra of $A$ and consists precisely
of the fixed points of $R_a$.
\item If $A\in W$, then $R_a$ is an endomorphism of $A$.
\end{enumerate}
\end{lemma}
\begin{proof}
\textup{(i)} First suppose that $A$ is a bichain. If $R_a(u)=u$,
both equalities in \eqref{sp:absorb} hold at $u$. Otherwise, by
Proposition~\ref{prop:right-bichain}\textup{(i)}, $R_a(u)=a$ and
$a$ strictly dominates $u$. Hence $au=a$ and $a+u=a$. Since
$R_a(a)=a$, we get
\[
 R_a^2(u)=R_a(u),\qquad a\star R_a(u)=a\star a=a=a\star u .
\]
Since $A$ is a bichain, $R_a(x)\star R_a(y)$ equals either
$R_a(x)$ or $R_a(y)$, both of which are fixed by $R_a$. Thus
\[
        R_a(R_a(x)\star R_a(y))=R_a(x)\star R_a(y).
\]
This identity and \eqref{sp:absorb} hold throughout $\BCh$.
Idempotence identifies the image of $R_a$ with its set of fixed
points, and the last identity gives closure under both operations.

\textup{(ii)} Suppose that $A\in W$. Applying \eqref{sp:orderlaw}
to $(y,x,xa)$ gives
\[
 R_a(xy)=yx+y(xa)\le_{\cdot}x+xa=R_a(x).
\]
By symmetry $R_a(xy)\le_{\cdot}R_a(y)$ as well. Since multiplication
is the meet in this order, we obtain
\[
             R_a(xy)\le_{\cdot}R_a(x)R_a(y).
\]
The reverse inequality holds in every bichain, where $xy$ is
either $x$ or $y$, and hence throughout $\BCh$. Thus
$R_a(xy)=R_a(x)R_a(y)$.

Interchanging the two operations takes bichains to bichains and
takes $3_n$ to an isomorphic copy of itself (interchange $1$ and
$2$). Since $W$ consists of the members of $\BCh$ having no
subalgebra isomorphic to $3_n$, it is closed under this duality.
Birkhoff's equation $u(u+a)=u+ua$ shows that the map $R_a$ is
unchanged by duality. Applying the multiplicative case to the
dual algebra therefore gives
$R_a(x+y)=R_a(x)+R_a(y)$.
\end{proof}

We next show how to separate two term values in a single bichain
while preserving the property of being a right identity. The
example at the end of Section~\ref{sec:prelim} explains why we
must choose the representation of $A$ with care.

\begin{lemma}\label{sp:lifts}
Let $A\in\BCh$ be finite and fix an assignment of a finite set of
variables in $A$. If $s_A\ne t_A$ for two terms in these variables,
there is an assignment of the same variables in a finite bichain
$C$ such that $s_C\ne t_C$ and, for every term $w$ in these
variables,
\begin{equation}\label{sp:right-lift}
             w_A\in I(A)\quad\Longrightarrow\quad w_C\in I(C).
\end{equation}
\end{lemma}
\begin{proof}
Birkhoff's HSP theorem gives a surjective homomorphism
$\pi\colon D\to A$, where $D$ is a subalgebra of a product of
bichains. Choose one preimage of each element of $A$. These
preimages generate a finite subalgebra $F$ of $D$ since $\BCh$
is locally finite.

Choose a subalgebra $U$ of $F$ of least size with $\pi(U)=A$,
and put $q=\pi|_U$. Suppose $u\in U$ and $q(u)\in I(A)$. Then
for every $v\in U$,
\[
              q(R_u(v))=R_{q(u)}(q(v))=q(v).
\]
Thus $R_u(U)$ maps onto $A$. By Lemma~\ref{sp:param}\textup{(i)},
$R_u(U)$ is a subalgebra of $U$. The minimality of $U$ therefore
gives $R_u(U)=U$. Since $R_u$ fixes every element of its image,
it fixes all of $U$. Hence $u\in I(U)$.

Lift the assignment to $U$ by choosing $x_U$ with $q(x_U)=x_A$
for each variable $x$. Then $q(w_U)=w_A$ for every term $w$.
In particular, $s_U\ne t_U$. Choose a projection $\pi_i$ separating
these two elements, put $C=\pi_i(U)$ and set $x_C=\pi_i(x_U)$.
Then $C$ is a finite bichain and $s_C\ne t_C$. If $w_A\in I(A)$,
we have just shown that $w_U\in I(U)$. Since the surjective
homomorphism $\pi_i\colon U\to C$ preserves right identities, we obtain
$w_C=\pi_i(w_U)\in I(C)$.
\end{proof}

We now use the retractions $R_a$ to compare the values of $s$ and
$t$ in a minimal counterexample to $s\approx t$.

\begin{lemma}\label{lem:values}
Let $A\in W$ and suppose that $s\approx t$ holds in every proper
subalgebra of $A$. Fix an assignment in $A$ with $s_A\ne t_A$.
After interchanging $s$ and $t$ if necessary, the following hold.
\begin{enumerate}[label=\textup{(\roman*)},leftmargin=1.2\parindent]
\item $s_A\in I(A)$.
\item Put $p=t_A$. For either operation $\star$
and all $x,y\in A$,
\[
 R_p(x\star y)\ne x\star y\quad\Longrightarrow\quad x,y\in I(A).
\]
\end{enumerate}
\end{lemma}
\begin{proof}
\textup{(i)} Let $d\in A\setminus I(A)$. By Lemma~\ref{sp:param},
$R_d$ is an idempotent endomorphism distinct from the identity. Its image
is therefore a proper subalgebra of $A$. Applying $R_d$ to the
values of the variables gives an assignment in this image, where
$s\approx t$ holds. Thus $R_d(s_A)=R_d(t_A)$. By
\eqref{sp:absorb}, for either operation $\star$ we have
\[
 d\star s_A=d\star R_d(s_A)=d\star R_d(t_A)=d\star t_A.
\]

If both $s_A$ and $t_A$ were outside $I(A)$, taking $\star=\cdot$
and substituting $d=s_A$ and $d=t_A$ in turn would give
\[
                        s_A=s_At_A=t_A,
\]
a contradiction. Interchanging $s$ and $t$ if necessary, we may
therefore assume $s_A\in I(A)$.

\textup{(ii)} Put $e=s_A$ and $p=t_A$. By the calculation in
\textup{(i)}, $dp=de$ and $d+p=d+e$ for every $d\in A\setminus I(A)$.
Since $R_e$ is the identity, for every $y\in A$ we obtain
\[
 R_p(dy)=dy+y(dp)=dy+y(de)=R_e(dy)=dy.
\]
For addition we use Birkhoff's equation to write
\[
 \begin{aligned}
 R_p(d+y)&=(d+y)(d+y+p)\\
         &=(d+y)(d+y+e)=R_e(d+y)=d+y.
 \end{aligned}
\]
By commutativity the same conclusion holds if the second input
lies outside $I(A)$. This proves \textup{(ii)}.
\end{proof}

Recall that $2$ is the unique element of $\mathrm B$ outside
$I(\mathrm B)$. In both orders, $1$ precedes $2$ and $4$ follows
$2$, whereas the two orders disagree on $2$ and $3$. These
relative positions suggest how to assign values in $\mathrm B$
to elements of a bichain $C$.

Fix $\zeta\in C$ and define $\chi\colon C\to\mathrm B$ by
\[
 \chi(v)=
 \begin{cases}
   1,&v<_{\cdot}\zeta\text{ and }v<_+\zeta,\\
   2,&v=\zeta,\\
   4,&\zeta<_{\cdot}v\text{ and }\zeta<_+v,\\
   3,&\text{otherwise}.
 \end{cases}
\]
The map $\chi$ need not be a homomorphism, as
Example~\ref{ex:dominated} shows. We apply it only to the values of
the variables and then evaluate the term in $\mathrm B$.

\begin{lemma}\label{lem:chi}
Given an assignment in the bichain $C$, set
$x_{\mathrm B}=\chi(x_C)$ for every variable $x$. For every term $w$,
\begin{enumerate}[label=\textup{(\roman*)},leftmargin=1.2\parindent]
\item if $w_C=\zeta$, then $w_{\mathrm B}=2$,
\item if $w_{\mathrm B}=2$ and $w_C\in I(C)$, then
$R_\zeta(w_C)=\zeta$.
\end{enumerate}
\end{lemma}
\begin{proof}
Starting from $w$, we repeatedly pass from a term $u$ to one of
its immediate subterms $v$ so that
\[
 u_C\le_{\cdot}v_C,\qquad v_{\mathrm B}\le_+u_{\mathrm B}.
\]
If $u$ is a product, the first inequality holds for either factor,
so we choose one with $v_{\mathrm B}=u_{\mathrm B}$. If $u$ is a
sum, the second inequality holds for either summand, so we choose
one with $v_C=u_C$. Such choices are possible since both $C$ and
$\mathrm B$ are bichains.

Continuing in this way, we reach a variable $x$. Starting again
from $w$ and interchanging the roles of $C$ and $\mathrm B$, we
obtain a variable $y$. Since $z_{\mathrm B}=\chi(z_C)$ for every
variable $z$, the two paths give
\begin{equation}\label{sp:witnesses}
\begin{aligned}
  w_C&\le_{\cdot} x_C, & \chi(x_C)&\le_+ w_{\mathrm B},\\
  y_C&\le_+ w_C,       & w_{\mathrm B}&\le_{\cdot}\chi(y_C).
\end{aligned}
\end{equation}

\textup{(i)} We first record what happens at the two extreme values
of $\mathrm B$. If $w_{\mathrm B}=1$, the first line of
\eqref{sp:witnesses} forces $\chi(x_C)=1$, since $1$ is least in
the join order of $\mathrm B$. Thus $w_C\le_{\cdot}x_C<_{\cdot}\zeta$.
If $w_{\mathrm B}=4$, the second line forces $\chi(y_C)=4$, since
$4$ is greatest in the meet order of $\mathrm B$. Thus
$\zeta<_+y_C\le_+w_C$. In particular,
\[
             w_C=\zeta\quad\Longrightarrow\quad
             w_{\mathrm B}\in\{2,3\}.
\]

We now prove by induction on $w$ that $w_C=\zeta$ implies
$w_{\mathrm B}=2$. For a variable this follows from the definition
of $\chi$. Suppose $w=u\star v$ and $w_C=\zeta$. Since $C$ is a
bichain, at least one of $u_C,v_C$ equals $\zeta$, say $u_C$.
By induction $u_{\mathrm B}=2$. In $\mathrm B$ a product with one
input equal to $2$ lies in $\{1,2\}$, and a sum with one input equal
to $2$ lies in $\{2,4\}$. In either case the only possibility left
is $w_{\mathrm B}=2$.

\textup{(ii)} Suppose $w_{\mathrm B}=2$ and $w_C\in I(C)$.
By \eqref{sp:witnesses}, $y_C\le_+w_C$ and $w_C\le_{\cdot}x_C$.
Applying Proposition~\ref{prop:right-bichain}\textup{(ii)} with
$a=w_C$, we obtain
\[
 y_C\le_{\cdot}w_C\le_{\cdot}x_C,\qquad y_C\le_+w_C\le_+x_C.
\]

If $w_C<_{\cdot}\zeta$, then $w_C<_+\zeta$ by
Proposition~\ref{prop:right-bichain}\textup{(ii)}. Hence $\chi(y_C)=1$,
contrary to $2=w_{\mathrm B}\le_{\cdot}\chi(y_C)$. Similarly, if
$\zeta<_+w_C$, then $\zeta<_{\cdot}w_C$, so $\chi(x_C)=4$,
contrary to $\chi(x_C)\le_+w_{\mathrm B}=2$. Thus
$\zeta\le_{\cdot}w_C$ and $w_C\le_+\zeta$, which gives
\[
              R_\zeta(w_C)=w_C+w_C\zeta=w_C+\zeta=\zeta.
\]
\end{proof}

\begin{example}\label{ex:dominated}
The conclusion $R_\zeta(w_C)=\zeta$ in
Lemma~\ref{lem:chi}\textup{(ii)} cannot in general be strengthened
to $w_C=\zeta$, although the latter equality holds whenever $w$
is a variable.
Let $C$ be the bichain labelled $E$ in \cite[Figure~2]{Harding2017b},
with $1,2,3,4$ renamed $a,b,c,d$, respectively. Its orders are
\[
 a<_{\cdot}b<_{\cdot}c<_{\cdot}d,\qquad
  b<_{+}d<_{+}a<_{+}c .
\]
Put $\zeta=a$. Then $b\in I(C)$ and $a$ strictly dominates $b$.
The values of $\chi$ at $a,b,c,d$ are $2,3,4,3$, respectively.
For $w=y(x+zv)$ assign $(x,y,z,v)=(a,b,c,d)$ in $C$. Then
\[
 w_C=b(a+cd)=b,\qquad
 w_{\mathrm B}=3(2+4\cdot3)=2\ne 3=\chi(b).
\]
Thus $w_C=b\ne\zeta$, while $R_\zeta(w_C)=R_a(b)=a=\zeta$.
\end{example}

\section{Main theorem}\label{sec:main}

\begin{theorem}\label{thm:main}
The splitting variety of $3_n$ in $\BCh$ is $\V(\mathrm B)$.
Equivalently, $\V(\mathrm B)$ is defined within $\BCh$ by
the identity \eqref{intro:relative}.
\end{theorem}

\begin{proof}
As shown in Section~\ref{sec:prelim}, $\V(\mathrm B)\subseteq W$.
For the reverse inclusion, it suffices to show that every identity
of $\mathrm B$ holds throughout $W$.

Suppose an identity $s\approx t$ of $\mathrm B$ fails in a member
of $W$. The values of the variables witnessing this failure
generate a finite subalgebra by local finiteness of $\BCh$.
We may therefore choose a finite $A\in W$ of least size in which
$s\approx t$ fails.

Fix an assignment in $A$ with $s_A\ne t_A$. By minimality,
$s\approx t$ holds in every proper subalgebra of $A$. By
Lemma~\ref{lem:values}\textup{(i)}, interchanging $s$ and $t$ if
necessary, we may assume $s_A\in I(A)$. Put $p=t_A$.

By Lemma~\ref{sp:lifts}, choose an assignment in a bichain $C$
with $s_C\ne t_C$ for which \eqref{sp:right-lift} holds for every
term in the variables of $s$ and $t$. Put $\zeta=t_C$ and set
$x_{\mathrm B}=\chi(x_C)$ for each variable $x$.
Lemma~\ref{lem:chi}\textup{(i)} gives $t_{\mathrm B}=2$, so
$s_{\mathrm B}=2$ because $s\approx t$ holds in $\mathrm B$.
Since $s_A\in I(A)$, \eqref{sp:right-lift} gives $s_C\in I(C)$. Hence
Lemma~\ref{lem:chi}\textup{(ii)} gives
\[
                  R_\zeta(s_C)=\zeta\ne s_C.
\]
In particular, $\zeta\notin I(C)$.

Choose a subterm $w$ of $s$ with the fewest operation symbols
among those satisfying
\[
                 w_{\mathrm B}=2,\qquad w_A\in I(A).
\]
Such a subterm exists since $s$ itself satisfies both conditions.
By \eqref{sp:right-lift}, $w_C\in I(C)$, so $w_C\ne\zeta$.
Thus $w$ cannot be a variable, for then
$w_{\mathrm B}=\chi(w_C)=2$ would imply $w_C=\zeta$.
Write $w=u\star v$, where $\star\in\{\cdot,+\}$.

By Lemma~\ref{lem:chi}\textup{(ii)}, $R_\zeta(w_C)=\zeta\notin I(C)$.
The term $\tau(w,t)$ has value $R_\zeta(w_C)$ in $C$ and
$R_p(w_A)$ in $A$. Applying the contrapositive of
\eqref{sp:right-lift} to this term gives $R_p(w_A)\notin I(A)$.
Since $w_A\in I(A)$, we have $R_p(w_A)\ne w_A$. Thus
Lemma~\ref{lem:values}\textup{(ii)} gives $u_A,v_A\in I(A)$.
Each operation of $\mathrm B$ returns one of its arguments, so
$w_{\mathrm B}=2$ implies that $u_{\mathrm B}=2$ or
$v_{\mathrm B}=2$. Thus one of $u$ and $v$ satisfies both conditions,
contrary to the minimality of $w$.

This contradiction proves that $W=\V(\mathrm B)$. The second
assertion follows since \eqref{intro:relative} defines $W$
within $\BCh$.
\end{proof}

The conjecture settled by Theorem~\ref{thm:main} arose from the
search for an equational basis for the two convolution operations
on the truth values of type-2 fuzzy sets \cite[Section~8.5]{Harding2016}.

Let $\mathrm M=\Map([0,1],[0,1])$. For $f,g\in\mathrm M$
and $r\in[0,1]$, the two convolutions are defined by
\begin{align*}
 (f\sqcap g)(r)&=\bigvee_{u\wedge v=r}\bigl(f(u)\wedge g(v)\bigr),\\
 (f\sqcup g)(r)&=\bigvee_{u\vee v=r}\bigl(f(u)\wedge g(v)\bigr).
\end{align*}
Here $u,v$ range over $[0,1]$, $\wedge$ and $\vee$ denote minimum
and maximum, respectively, and $\bigvee$ denotes supremum. We take
$\sqcap$ as multiplication and $\sqcup$ as addition.
Harding, Walker and Walker \cite[Theorem~40]{Harding2010} proved that
\[
             \V(\mathrm M,\sqcap,\sqcup)=\V(\mathrm B).
\]
Thus Theorem~\ref{thm:main} gives the following characterization.

\begin{corollary}\label{cor:truth}
For $A\in\BCh$ the following conditions are equivalent.
\begin{enumerate}[label=\textup{(\arabic*)},leftmargin=1.2\parindent]
\item $A\in\V(\mathrm B)$.
\item $A$ satisfies every identity of $(\mathrm M,\sqcap,\sqcup)$.
\item $A$ satisfies \eqref{intro:relative}.
\item $A$ has no subalgebra isomorphic to $3_n$.
\end{enumerate}
\end{corollary}
\begin{proof}
Since $(\mathrm M,\sqcap,\sqcup)$ and $\mathrm B$ generate the same
variety, (1) and (2) are equivalent. Theorem~\ref{thm:main} gives
the equivalence of (1) and (3). As recalled in the introduction,
(3) and (4) each characterize membership in $W$.
\end{proof}

\section{Bichains in subvarieties}\label{sec:obstruction}

By \cite[Propositions~2.4 and~7.1]{Harding2012}, an algebra in $\BCh$
fails \eqref{intro:relative} if and only if it contains a copy of
$3_n$. We give a direct construction of such a copy from any
assignment at which the identity fails.

\begin{proposition}\label{obs:threecriterion}
Let $A\in\BCh$. For $p,x,y\in A$, put
\[
                 Q=px+py,\qquad K=(x+y)Q.
\]
For $v\in\{x,y\}$, write
\[
                 a_v=R_K(v),\qquad b_v=R_Q(v).
\]
If $K\ne Q$, then $a_v\ne b_v$ for at least one $v\in\{x,y\}$.
For every such $v$, the map
\[
             1\mapsto a_v,\qquad 2\mapsto b_v,\qquad 3\mapsto v
\]
embeds $3_n$ into the subalgebra of $A$ generated by $p,x,y$.

Consequently, $A$ fails \eqref{intro:relative} if and only if it
contains a subalgebra isomorphic to $3_n$.
\end{proposition}

\begin{proof}
By \eqref{sp:orderlaw}, the assignment violates \eqref{intro:relative}
exactly when $K\ne Q$.

We first examine the construction in a bichain. By symmetry,
we may assume $x+y=x$, so $K=xQ$.

Suppose $K\ne Q$. Then $K=x<_{\cdot}Q$. Since $Q\in\{px,py\}$,
we have $Q\le_{\cdot}p$, whence $px=x$. Thus $Q=x+py\ne x$,
which gives $Q=py$ and $x<_+Q$. We therefore have
\[
          x=K<_{\cdot}Q\le_{\cdot}y,\qquad y\le_+x<_+Q.
\]
Using $R_t(v)=v+vt$, we obtain the following values of $R_K$
and $R_Q$ at $x$ and $y$.
\[
\begin{array}{c|cc}
  & R_K(-) & R_Q(-)\\
\hline
x & x & x\\
y & x & Q
\end{array}
\]
For each row, the input $v$ and the two values $a_v,b_v$ satisfy
\begin{equation}\label{obs:threeorders}
 a_v\le_{\cdot}b_v\le_{\cdot}v,\qquad v\le_+a_v\le_+b_v.
\end{equation}
Adding the entries in each of the two value columns gives
\[
           a_x+a_y=x+x=K,\qquad b_x+b_y=x+Q=Q.
\]

Now suppose $K=Q$. Then
\[
                  a_v=b_v=v+vQ=v(v+Q),
\]
so \eqref{obs:threeorders} still holds. Since $xQ=Q$, we have
$a_x=b_x=x+Q$ and $a_y=b_y\in\{y,Q\}$. As $y\le_+x$, both
column sums equal $x+Q$.

Multiplying the column sums by $Q$ gives the same formulas in
both cases. In the first case, $QK=K$ and $QQ=Q$. In the second,
$Q(x+Q)=Q=K$ since $x+Q$ is either $x$ or $Q$. Hence
\[
                 Q(a_x+a_y)=K,\qquad Q(b_x+b_y)=Q.
\]
These two equalities and the weak inequalities in
\eqref{obs:threeorders} can all be written as identities.
They therefore hold throughout $\BCh$.

Returning to an arbitrary $A\in\BCh$, suppose $K\ne Q$.
The two equalities show that we cannot have both $a_x=b_x$
and $a_y=b_y$. Choose any $v\in\{x,y\}$ with $a_v\ne b_v$.

If $a_v=v$, the first chain in \eqref{obs:threeorders} forces
$a_v=b_v$. Similarly, if $b_v=v$, the second chain forces
$a_v=b_v$. Thus the three elements are distinct, and
\[
        a_v<_{\cdot}b_v<_{\cdot}v,\qquad v<_+a_v<_+b_v.
\]
These are precisely the orders of $3_n$. Since $a_v,b_v,v$ all
belong to the subalgebra generated by $p,x,y$, the desired
embedding follows.

Conversely, in any copy of $3_n$, the assignment $(p,x,y)=(2,1,3)$
gives $K=1\ne 2=Q$, so \eqref{intro:relative} fails.
\end{proof}

\begin{remark}\label{rem:three-terms}
The construction in Proposition~\ref{obs:threecriterion} is closely
related to that in \cite[proof of Proposition~7.1]{Harding2012}.
The three terms used there are
\[
                   H(Z+XYZ),\qquad H,\qquad Z,
\]
where $H=Z+YZ+XYZ$. Substituting $(K,Q,v)$ for $(X,Y,Z)$ yields
precisely $a_v,b_v,v$. Indeed, $KQ=K$ gives $Z+XYZ=v+vK=a_v$,
and \eqref{obs:threeorders} gives $H=v+vQ+vK=b_v+a_v=b_v$.
Thus $H(Z+XYZ)=b_va_v=a_v$.
\end{remark}

\begin{corollary}\label{cor:maps}
For $A\in\BCh$ the following conditions are equivalent.
\begin{enumerate}[label=\textup{(\arabic*)},leftmargin=1.2\parindent]
\item $A\in\V(\mathrm B)$.
\item For every $a\in A$, $R_a$ is an endomorphism of $A$.
\item For every $a\in A$ and all $x,y\in A$,
$R_a(xy)=R_a(x)R_a(y)$.
\item For every $a\in A$ and all $x,y\in A$,
$R_a(x+y)=R_a(x)+R_a(y)$.
\end{enumerate}
\end{corollary}
\begin{proof}
Theorem~\ref{thm:main} and Lemma~\ref{sp:param}\textup{(ii)}
show that (1) implies (2).
Clearly (2) implies both (3) and (4). In $3_n$ we have
\begin{align*}
 R_1(2\cdot3)&=2\ne1=R_1(2)R_1(3),\\
 R_2(3+1)&=1\ne2=R_2(3)+R_2(1).
\end{align*}
Each of (3) and (4) is an identity and thus passes to subalgebras.
Either one excludes a copy of $3_n$, so either one implies (1)
by Corollary~\ref{cor:truth}.
\end{proof}

The quantifier \emph{for every $a$} is essential in (3) and (4).
In $3_n$, $R_1$ and $R_2$ fix $1$ and $2$ and send $3$ to $1$ and
$2$, respectively. Thus $R_1$ preserves addition and $R_2$ preserves
multiplication, although neither preserves both operations.

As observed in the introduction, Theorem~\ref{thm:main} implies
that $\V(\mathrm B)$ is uniquely determined among the subvarieties
of $\BCh$ by the bichains it contains. Does this hold for every
subvariety of $\BCh$?

This question is equivalent to that of Harding and Romanowska
\cite[Problem~6]{Harding2017b}, who asked whether every subvariety of
$\BCh$ is generated by the bichains it contains. Indeed, a
subvariety and the variety generated by its bichains contain
exactly the same bichains, so uniqueness would force them to
coincide. Conversely, if every subvariety is generated by its
bichains, any two subvarieties containing the same bichains
must coincide.

The following theorem gives a negative answer even for subvarieties
properly containing $\V(\mathrm B)$.

\begin{theorem}\label{thm:six}
There exist a subvariety $\mathcal U$ with
\[
          \V(\mathrm B)\subsetneq\mathcal U\subsetneq\BCh
\]
and a six-element algebra $A\in\mathcal U$ such that neither
$\mathcal U$ nor $\V(A)$ is generated by its bichains.
\end{theorem}
\begin{proof}
We construct two subvarieties $\mathcal U_0\subsetneq\mathcal U$
containing exactly the same bichains, together with a six-element
algebra $A\in\mathcal U\setminus\mathcal U_0$.

Consider the following two identities, where $a$ abbreviates $x+w$.
\begin{align}
 R_{y+azw}(x)&\approx R_{y+zw}(x),\label{six:first}\\
 R_{y+azw}(a)&\approx R_{y+zw}(a).\label{six:second}
\end{align}
Let $\mathcal U_0$ and $\mathcal U$ be the subvarieties of
$\BCh$ defined by \eqref{six:first} and
\eqref{six:second}, respectively.
Substituting $x+w$ for $x$ in \eqref{six:first} leaves $a$ unchanged
and gives \eqref{six:second}. Thus $\mathcal U_0\subseteq\mathcal U$.

At any assignment with $a=x$, the two identities agree. If $a=w$,
then $azw=zw$, so both identities hold. In a bichain these are
the only possibilities. Hence $\mathcal U_0$ and $\mathcal U$
contain exactly the same bichains.

In $\mathrm B$, every $R_t$ fixes $1,2,4$, so we need only check
\eqref{six:first} at $x=3$. Then $a=w$ unless $w=1$, in which
case $azw=zw=1$. Thus $\V(\mathrm B)\subseteq\mathcal U_0$.

To separate the two identities, we need $a=x+w\notin\{x,w\}$.
We shall arrange that whenever $x\ne w$, every $R_b$ fixes $x+w$.
This will ensure that \eqref{six:second} holds while still allowing
\eqref{six:first} to fail.

Following the notation of Harding and Romanowska \cite{Harding2017b},
we write $B_4$ for the bichain with orders
\[
 1<_{\cdot}2<_{\cdot}3<_{\cdot}4,\qquad
 4<_{+}2<_{+}1<_{+}3.
\]
Write $ij$ for the pair $(i,j)$ and use a dot for products of
such pairs. Since $1$ is least in the meet order of $B_4$ and
$3$ is greatest in its join order, every $R_t$ on $B_4$ fixes
$1$ and $3$. Hence every $R_d$ on $B_4\times B_4$ fixes
\[
                         L=\{1,3\}^2
\]
pointwise.

We choose $22$ and $14$ as candidates for $x$ and $w$, since
$22+14=12\notin\{22,14\}$. Together with $L$, they generate
the subalgebra
\[
                 D=L\cup\{1,2\}^2\cup\{14\}.
\]
Indeed, the two remaining elements of $D$ are $12=22+14$ and
$21=22\cdot31$.
Each square is a subalgebra of $B_4\times B_4$. Across the two squares,
the product lies in $\{1,2\}^2$ and the sum lies in $L$.
Since $4$ is greatest in the meet order and least in the join
order, combining $14$ with a pair in either square leaves the
second coordinate of that pair unchanged and keeps the result
in the same square. Thus $D$ is a subalgebra of $B_4\times B_4$.

We therefore seek a quotient of $D$ in which the sum of any two
distinct elements lies in the image of $L$.
In the join order of $D$, $22$ is the least element of
$D\setminus\{14\}$ and is incomparable with $14$. Thus $22$ and
$14$ are both minimal, so neither can be the sum of two distinct
elements. Hence
\[
           u\ne v\quad\Longrightarrow\quad u+v\in L\cup\{12,21\}
           \qquad(u,v\in D).
\]
Since $12+21=11$, any congruence identifying $12$ and $21$ also
identifies them with $11$ by idempotence. We therefore take
$F=\{11,12,21\}$ as one class and leave all other classes
singletons. This defines a congruence, since for $k\in F$ and
$u\in D$ we have $k\cdot u\in F$ and
\[
       k+u=u\quad\text{if }u\in L,\qquad
       k+u\in F\quad\text{otherwise}.
\]
Let $\pi\colon D\to A$ be the quotient map. Since $\pi$ is injective
on $L$, we identify $L$ with its image. Thus
\[
          A=L\cup\{p,q\},\qquad p=\pi(22),\quad q=\pi(14).
\]
As a quotient of $D$, the six-element algebra $A$ belongs to $\BCh$.

The sum of any two distinct elements of $A$ now lies in $L$.
Indeed, if $x=\pi(u)$ and $w=\pi(v)$ are distinct, then
$u\ne v$, so
\[
              x+w=\pi(u+v)\in\pi(L\cup\{12,21\})=L.
\]
Moreover, every $R_b$ on $A$ still fixes $L$ pointwise, since
for $b=\pi(d)$ and $\ell\in L$ we have
\[
                  R_b(\ell)=\pi(R_d(\ell))=\ell.
\]
Thus, if $x\ne w$, both sides of \eqref{six:second} equal $x+w$.
If $x=w$, then $a=w$ and the two subscripts agree.
Hence $A\in\mathcal U$.

To make \eqref{six:first} fail, take $x=p$ and $w=q$, so that
$a=p+q=\pi(12)=11$ differs from both $x$ and $w$. With $y=31$
and $z=13$, we have $zw=13$ and $azw=11$. The two subscripts
are therefore $31$ and $33$. Since $p\cdot 31=\pi(21)=11$ and
$p\cdot 33=p$, we obtain
\[
                 R_{31}(p)=11\ne p=R_{33}(p).
\]
Thus $A\in\mathcal U\setminus\mathcal U_0$.

Since $\V(\mathrm B)\subseteq\mathcal U_0$, we have
$A\notin\V(\mathrm B)$. By Corollary~\ref{cor:truth}, $A$
contains a copy of $3_n$. Thus $3_n$ belongs to $\mathcal U$ and
hence to $\mathcal U_0$, since the two varieties contain the same
bichains. As $3_n\notin\V(\mathrm B)$, we obtain
\[
          \V(\mathrm B)\subsetneq\mathcal U_0\subsetneq\mathcal U.
\]

Finally, every bichain in $\mathcal U$ belongs to $\mathcal U_0$,
and the same holds for every bichain in $\V(A)\subseteq\mathcal U$.
In either case the variety generated by these bichains is contained
in $\mathcal U_0$ and hence omits $A$. Since both $\mathcal U$ and
$\V(A)$ contain $A$, neither is generated by its bichains.
In particular, $\mathcal U\subsetneq\BCh$, since $\BCh$ is
generated by all bichains.
\end{proof}

\begin{remark}\label{rem:incomparable}
For the algebra $A$ constructed in the proof of Theorem~\ref{thm:six},
the varieties $\V(A)$ and $\V(\mathrm B)$ are incomparable.
Indeed, $A$ contains a copy of $3_n$, so $A\notin\V(\mathrm B)$.
On the other hand, $A$ satisfies
\[
                 R_{xz}(x+y)\approx R_{yz}(x+y).
\]
For $x=y$ the subscripts agree. For $x\ne y$ we have $x+y\in L$,
so both sides equal $x+y$.
In $\mathrm B$, taking $(x,y,z)=(3,1,2)$ gives $R_2(3)=2$
on the left and $R_1(3)=3$ on the right. Thus $\mathrm B\notin\V(A)$.
\end{remark}


\section*{AI Declaration}

We recognized the key role of right identities for $\tau$ in
Theorem~\ref{thm:main} while analyzing examples with computational
help from ChatGPT. We developed this insight into a proof through
discussions with ChatGPT, which later suggested a simplification
using a minimal subterm.

In Theorem~\ref{thm:six}, we used a six-element algebra to prove
directly that two distinct subvarieties can contain exactly the same
bichains. We used Codex to program the search that led to this
algebra and ChatGPT to test \eqref{six:first} and \eqref{six:second}
computationally.

ChatGPT also helped us organize the manuscript, draft and edit the
text, check for consistency, and assess readiness for submission.
We reviewed and revised the manuscript and take full responsibility
for its content.

\section*{Funding}
This work was supported by the National Natural Science Foundation
of China under grant nos.~12671089 and~12671561.


\end{document}